\documentclass{amsart}

\usepackage{amsmath}
\usepackage{amssymb}
\usepackage{amsthm}
\usepackage{latexsym}

\usepackage{enumitem}
\usepackage{graphicx}
\usepackage{tikz}
\usetikzlibrary{arrows.meta,calc,decorations.pathreplacing}
\usepackage{xcolor}
\usepackage{hyperref}
\usepackage{comment}

\usepackage[style=alphabetic]{biblatex}
\newtheorem{theorem}{Theorem}[section]
\newtheorem{lemma}[theorem]{Lemma}

\newtheorem{corollary}[theorem]{Corollary}

\theoremstyle{definition}

\newtheorem{remark}[theorem]{Remark}

\newcommand{\R}{\mathbb{R}}
\renewcommand{\epsilon}{\varepsilon}

\definecolor{planecol}{HTML}{36618E}   
\definecolor{accent}{HTML}{A63A28}     
\definecolor{imgcol}{HTML}{2E7D52}     

\pgfmathsetmacro{\az}{50}  \pgfmathsetmacro{\el}{28}
\pgfmathsetmacro{\ax}{-sin(\az)}  \pgfmathsetmacro{\ay}{-cos(\az)*sin(\el)}
\pgfmathsetmacro{\bx}{cos(\az)}   \pgfmathsetmacro{\by}{-sin(\az)*sin(\el)}
\pgfmathsetmacro{\cy}{cos(\el)}

\pgfmathsetmacro{\ps}{62}
\pgfmathsetmacro{\wy}{cos(\ps)}   \pgfmathsetmacro{\wz}{-sin(\ps)}

\pgfmathsetmacro{\PL}{-3.3}  \pgfmathsetmacro{\PR}{1.8}   
\pgfmathsetmacro{\QL}{-2.9}  \pgfmathsetmacro{\QR}{1.3}   
\pgfmathsetmacro{\YB}{-0.80} \pgfmathsetmacro{\YF}{1.55}
\pgfmathsetmacro{\TU}{-1.30} \pgfmathsetmacro{\TD}{1.20}
\pgfmathsetmacro{\XC}{-1.65} \pgfmathsetmacro{\RR}{0.82}  
\pgfmathsetmacro{\aa}{-40}   \pgfmathsetmacro{\ab}{140}
\pgfmathsetmacro{\ba}{-100}  \pgfmathsetmacro{\bb}{80}

\begin{document}

\author{Paige Bright}
\address{
Department of Mathematics\\
Massachusetts Institute of Technology\\
Cambridge, MA 02142, USA}
\email{paigeb@mit.edu}
 

\date{}

\title[Discrete Orthogonal Projections]{Discrete Orthogonal Projections}

\begin{abstract}
Given $\theta \in\mathbb{S}^{n-1}$, let $\pi_{\theta^\perp}: \R^n \to \theta^\perp \simeq \R^{n-1}$ be orthogonal projection onto $\theta^\perp$.
The Szemer\'edi--Trotter theorem gives that for finite $X\subset \R^n$ and $\Lambda \subset \mathbb{S}^{n-1}$,
\[
\max_{\theta \in \Lambda} |\pi_{\theta^\perp}(X)| \gtrsim \min\{|\Lambda|^{\frac{1}{2}}|X|^{\frac{1}{2}}, |X|\}.
\]
We improve this bound under reasonable nonconcentration conditions on $\Lambda$ up to a logarithmic loss.
\end{abstract}

\dedicatory{In honor of Alex Iosevich's 60th birthday.}

\maketitle


\section{Introduction}

Given $\theta \in\mathbb{S}^{n-1}$, let $\pi_{\theta^\perp}: \R^n \to \theta^\perp \simeq \R^{n-1}$ denote orthogonal projection onto $\theta^\perp.$ For $X\subset \R^n$, it is a standard and fruitful question in projection theory to ask: how often is the projection of $X$ ``large,'' and how often can the projection be ``smaller'' than expected.

The question is already interesting when $X$ is finite. Notice, immediately, that in order for $|\pi_{\theta^\perp}(X)| < |X|$, it must be the case that there exists $x,y\in X$ such that $\frac{y-x}{|y-x|} \in \{ \pm \theta\}.$ Given that $X$ can only determine $\binom{|X|}{2} \sim |X|^2$ such directions $\theta$, it follows that for all but finitely many $\theta$, $|\pi_{\theta^\perp}(X)| = |X|$. In other words, the orthogonal projection is \textit{typically} as large as it can be. To analyze this further, we can ask how often the orthogonal projection can be smaller than $|X|$. 

Thus, given $0 < s \leq |X|$, let 
\[
E_s(X) := \{\theta \in \mathbb{S}^{n-1} : |\pi_{\theta^\perp}(X)| < s\}.
\]
By our above analysis, it is clear that for all $s$, $E_s(X)$ is finite; bounds on this set are known as \textit{exceptional set estimates}. Using the celebrated Szemer\'edi--Trotter theorem \cite{SzemerediTrotter}, one can obtain a sharp bound on $E_s(X)$ in all dimensions; namely, for $s \leq |X|/2$, 
\begin{equation} \label{STStd}
|E_s(X)| \lesssim \max\{s^2 |X|^{-1}, 1\}.
\end{equation}
The proof follows by an immediate application of the Szemer\'edi--Trotter theorem to bound the number of incidences between $X$ and $\mathcal L = \bigcup_{\theta \in E_s(X)}\mathcal L_\theta$, where $\mathcal L_\theta$ are the fibers of $\pi_{\theta^\perp}$ that nontrivially intersect $X$. This will be proven further below.

Equation \eqref{STStd} is equivalent to the following statement: Given finite $X\subset \R^n$ and $\Lambda \subset \mathbb{S}^{n-1}$,
\begin{equation} \label{discreteSharpR2}
\max_{\theta \in \Lambda} |\pi_{\theta^\perp}(X)| \gtrsim \min\{|\Lambda|^{\frac{1}{2}} |X|^{\frac{1}{2}}, |X|\}.
\end{equation}
To see this equivalence, in one direction simply let $\Lambda = E_s(X);$ in the other, note that given $s^\ast = \max_{\theta \in \Lambda} |\pi_{\theta^\perp}(X)|$, $\Lambda \subset E_{s^\ast}(X)$. We improve this bound in all higher dimensions assuming $\Lambda$ is not concentrated in lower dimensional subspaces.

\begin{theorem} \label{mainthm}
Let $n \geq 2$ and $0 \leq m \leq n-2$. Let $X\subset \R^n$ and $\Lambda \subset \mathbb{S}^{n-1}$ be finite with $\Lambda$ not contained in an $(m+1)$-dimensional subspace of $\R^n$. Then, 
\[
\max_{\theta \in \Lambda} |\pi_{\theta^\perp}(X)|\geq \frac{c_m}{(\log |X|)^m} \min\{|\Lambda|^{\frac{1}{m+2}} |X|^{\frac{m+1}{m+2}}, |X|\}
\]
\end{theorem}

Before going into the proofs, let us begin by making a few remarks. Firstly, as noted earlier, the case $m = 0$ is precisely what one gets from the Szemer\'edi--Trotter theorem. Secondly, for the sake of comparison, if $\Lambda$ is simply a linearly independent collection of $(m+1)$ affinely independents points in $\mathbb{S}^{n-1}$, then the Loomis--Whitney inequality gives 
\[
\max_{\theta \in \Lambda} |\pi_{\theta^\perp}(X)| \geq |X|^{\frac{m+1}{m+2}}.
\]
In this sense, the additional factor of $|\Lambda|^{\frac{1}{m+2}}$ improves the Loomis--Whitney bound.

Our key tools towards proving Theorem \ref{mainthm}, which is carried out in Section \ref{sec2}, include the Szemer\'edi--Trotter theorem in the base case $m = 0$, and Beck's theorem from discrete geometry \cite{beck1983lattice} which handles the inductive step. Notably, Beck's theorem itself follows from the work of Szemer\'edi and Trotter, making this the main tool towards the result. 

If $\Lambda$ is even more nonconcentrated on lower dimensional subspaces, as a corollary we obtain bounds for projections onto higher codimension flats. Given $\theta_0,\dots, \theta_j \in \mathbb{S}^{n-1}$, let $\langle \theta_0,\dots, \theta_j\rangle$ denote their linear span. Moreover, given $V$ a linear subspace $V$, let $P_V: \R^n \to V$ denote the corresponding orthogonal projection.

\begin{corollary} \label{maincor}
    Let $n \geq 2$ and $0 \leq m \leq n-2$. For all $\epsilon>0$ sufficiently small depending on $m$, there exists a $\gamma_\epsilon$ such that the following holds. Let $X\subset \R^n$ and $\Lambda \subset \mathbb{S}^{n-1}$ be finite and satisfy 
    \[
    |\Lambda \setminus (V \cap \mathbb{S}^{n-1})| \geq (1-\epsilon)|\Lambda| \quad \forall V \text{ with } \dim V - 1 \leq m.
    \]
    Then, for all $0\leq j \leq m$,
    \begin{equation} \label{impST}
    \max_{\theta_0,\dots, \theta_j \in \Lambda}|P_{\langle \theta_0,\dots, \theta_j\rangle^\perp} (X)| \geq \frac{\gamma_\epsilon}{(\log|X|)^{E(j,m)}} \min\{|\Lambda|^{\frac{j+1}{m+2}} |X|^{\frac{m+1-j}{m+2}} , |X|\},
    \end{equation}
    where
    \[
    E(j,m) := \sum_{i=0}^{j} (m-i) = (j+1)m - \binom{j+1}{2}.
    \]
\end{corollary}

Notice that when $j = 0$ we have $E(0,m) = m$, so this recovers Theorem \ref{mainthm}, which is naturally our base case of this inductive statement. Additionally, note that if Theorem \ref{mainthm} held without a log loss, the corollary would hold without such a loss too. Our main tool towards Corollary \ref{maincor} is Beck's theorem, which moreover gives that the lower bound \eqref{impST} holds for a \textit{positive proportion} of tuples $(\theta_0,\dots, \theta_j) \in \Lambda^{j+1}$. We do not explore this further here. The corollary is proven in Section \ref{sec3}.

\subsection{Connections to Fractal Geometry}

Let us remark here that while throughout this paper we will be exploring the finite projection problems mentioned above, the work naturally has close ties to problems in fractal geometry. In fact, this paper serves as a companion paper to one of B.--Ren--Wang \cite{BRW}. In particular, each project influenced the other. However, before we can describe this, let us first introduce the appropriate fractal geometry background necessary to compare our results. See Remark \ref{rem} for more.

In the fractal geometry setting, we take $X\subset \R^n$ Borel, and start by asking how often the projection of $X$ is ``large.'' The Marstrand--Mattila projection theorem gives that for almost every $\theta \in \mathbb{S}^{n-1}$, 
\begin{equation} \label{marstrand-mattila}
\dim \pi_{\theta^\perp}(X) = \min\{\dim X, n-1\}.
\end{equation}
Notice that this is as large as the dimension can be; orthogonal projection is Lipschitz so the projection cannot be larger than $\dim X$, and we are projecting onto a hyperplane, so the projection cannot be larger than $n-1$ dimensional. It is then interesting to ask more quantitatively how often the orthogonal projection can be smaller than the right-hand side of \eqref{marstrand-mattila}. 

To this end, for $0 < s \leq \min\{\dim X, n-1\}$, let 
\[
E_s(X) := \{\theta \in \mathbb{S}^{n-1} : \dim \pi_{\theta^\perp}(X) < s\}.
\]
The Marstrand--Mattila projection theorem thus gives that for all such $s$, $E_s(X)$ has null measure as a subset of the sphere. Thus, it is reasonable to ask how large $E_s(X)$ can be in terms of Hausdorff dimension. There are a number of classical estimates to this end, but the sharp answer to this question was recently obtained in the plane by Orponen--Shmerkin \cite{orponen2023projections} and Ren--Wang \cite{KWFurstenberg}; for more on the prior history on this problem, we refer the reader to these articles and the references therein. The estimate they obtain is that for all $X\subset \R^2$ Borel and all $0 < s \leq \min\{\dim X, 1\}$, 
\[
\dim E_s(X) \leq \max\{2s- \dim X, 0\}.
\]
For comparison, this is equivalent to the following: Given $X\subset \R^2$ Borel, and $\Lambda \subset \mathbb{S}^{1}$ Borel with $\dim \Lambda>0$, 
\begin{equation} \label{R^2sharpfractal}
\sup_{\theta \in \Lambda} \dim \pi_{\theta^\perp}(X) \geq \min\left\{\frac{\dim \Lambda + \dim X}{2}, \dim X, 1\right\}.
\end{equation}
This is the appropriate fractal analogue of \eqref{discreteSharpR2}, as can be seen by taking the logarithm of the right-hand side of \eqref{discreteSharpR2}. 

It was then an interesting question to ask what happened in higher dimensions. To this end, work of Cholak et al. \cite{cholak2026} proves the following higher dimensional generalization of \eqref{R^2sharpfractal}. In particular, given an integer $0\leq m \leq n-2$, $X\subset \R^n$ and $\Lambda \subset \mathbb{S}^{n-1}$, and $\dim \Lambda > m $, they obtain that 
\begin{equation} \label{cholakeqn}
    \sup_{\theta \in \Lambda} \dim \pi_{\theta^\perp}(X) \geq \min\left\{\frac{\dim \Lambda + \dim X}{2}, \dim X, m+1\right\}.
\end{equation}
Moreover, they showed that this estimate is sharp. In this same vein, the Szemer\'edi--Trotter bound \eqref{discreteSharpR2} is sharp in all dimensions, if e.g. $X,\Lambda$ are contained in a $2$-dimensional linear subspace. As such, one can ask if given improvements to the Szemer\'edi--Trotter theorem in higher dimensions, can one improve \eqref{discreteSharpR2}?

\begin{remark}
    To this end, it is worth noting that the incidence theorem of Guth and Katz \cite{GuthKatz} can be used in $\R^3$ to prove Theorem \ref{mainthm} when $n = 3$ and $m=1$ without a logarithmic loss. Using this as a base case of Theorem \ref{mainthm}, one can remove a logarithm from the power for all $n \geq 3.$ We leave this to the interested reader. Moreover, given this, it is reasonable to ask whether or not the logarithmic loss can be removed in general; the author plans to explore this in followup work. 
\end{remark}

Finding such improvements is rather difficult to do directly. However, using ideas like radial projections and orthogonal projections on the sphere allow one to reduce the projective problems we consider to one lower dimension (and thus, apply inductive hypotheses). The same is true in the work of B.--Ren--Wang. Using the resolution of the Furstenberg set problem in the plane, they are able to improve radial projection estimates in the plane, and thus also gain improvements on (say) the 2-sphere in $\R^3$. Using this and related slicing methods, the authors were able to prove sharp Bourgain-type projection estimates. Namely, let $X\subset\R^n$ be Borel, and let $\Lambda\subset\mathbb{S}^{n-1}$ be a Borel set with $\dim\Lambda>0$ which is contained in an $(m+2)$-dimensional subspace and is quantitatively nonconcentrated near $(m+1)$-dimensional subspaces (see \cite[Definition 8]{BRW}). Then \cite[Corollary 13]{BRW} gives
\begin{equation} \label{BRWeqn}
\sup_{\theta \in \Lambda} \dim \pi_{\theta^\perp}(X) \geq \min\left\{\dim X, \min_{0\leq j \leq m+1} \frac{\max\{\dim \Lambda,j\} + (m+1-j)\dim X}{m+2-j}, m+1\right\}.
\end{equation}
When $m=n-2$ the containment assumption is vacuous, and \eqref{BRWeqn} is \cite[Theorem 10]{BRW}. Note that when $\dim\Lambda>m$, this recovers \eqref{cholakeqn}. Moreover, notice that when the minimum is obtained at $j = 0$, we obtain 
\[
\sup_{\theta \in \Lambda} \dim \pi_{\theta^\perp}(X) \geq \min\left\{\dim X, \frac{\dim \Lambda + (m+1)\dim X}{m+2}, m+1\right\}.
\]
Again, taking the logarithm of this result, one can see that it is the natural fractal analogue of Theorem \ref{mainthm}. Moreover, like Theorem \ref{mainthm}, \eqref{BRWeqn} can be iterated to obtain bounds for projections onto subspaces of higher codimension \cite[Corollary 13]{BRW}. When $\dim X+(m+1)\dim\Lambda\leq m+2$, the resulting bound has a closed form: under the hypotheses of \eqref{BRWeqn}, for all $0\leq j\leq m$,
\[
\sup_{\theta_0,\dots,\theta_j\in\Lambda}\dim P_{\langle\theta_0,\dots,\theta_j\rangle^\perp}(X)\geq\min\left\{\frac{(j+1)\dim\Lambda+(m+1-j)\dim X}{m+2}, \dim X\right\}.
\]
Taking the logarithm of the right-hand side of \eqref{impST}, this is the natural fractal analogue of Corollary \ref{maincor}.

\begin{remark}\label{rem}
    Based on the result of B.--Ren--Wang \eqref{BRWeqn}, it seemed reasonable to conjecture that Theorem \ref{mainthm} held for $\Lambda$ not contained in an $(m+1)$-dimensional subspace (rather than, say, simply nonconcentrated on such spaces). As such, when writing up the results here, I tried to limit myself to tools and techniques that (at least heuristically) had a fractal analogue in projection theory. For instance, the main ingredient towards Theorem \ref{mainthm} is Beck's theorem, which is a result about radial projections. However, we apply Beck's theorem to the sphere; careful work went into verifying that projective techniques could justify this application. On the other hand, once I was in the discrete setting, it seemed natural from the perspective of Beck's theorem to explore what happened when $\Lambda$ is sufficiently nonconcentrated near $(m+1)$-dimensional subspaces. This led to the derivation of Corollary \ref{maincor}; this led us to the exploration of results like \cite[Corollary 13]{BRW}. Our hope in presenting this companion paper is to elucidate how one can utilize topics in discrete geometry towards digesting more complicated (but numerologically similar) topics in fractal geometry.
\end{remark}

\subsection{Notation} 
\begin{figure}[ht]
    \centering
    \includegraphics[width=1\linewidth]{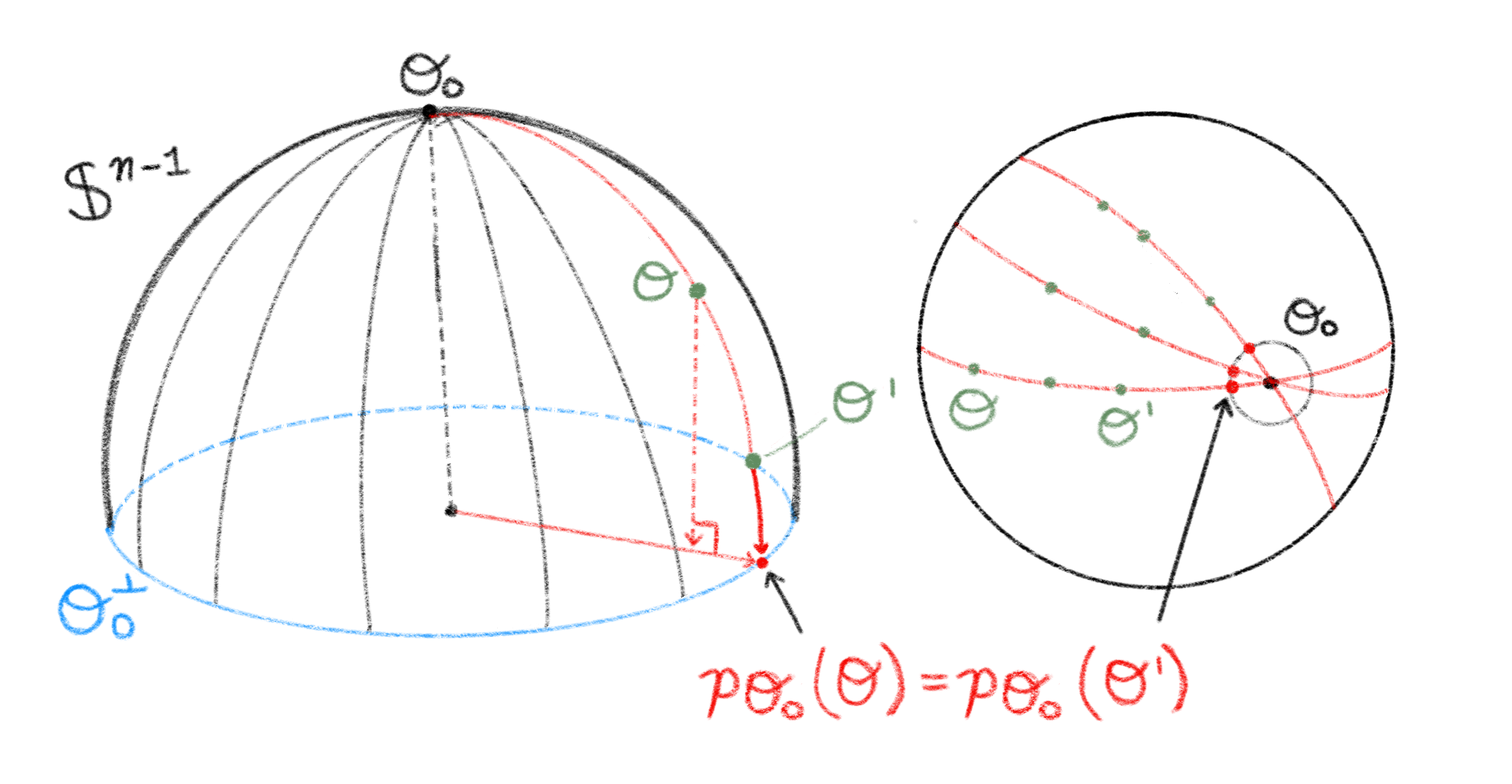}
    \caption{Depiction of $p_{\theta_0}$. On the left-hand side, we depict $p_{\theta_0}$ in the way that is most precise for technical application. However, we include the picture on the right-hand side to emphasize that $p_{\theta_0}$ should be understood as radial projection on the sphere in the appropriate sense.}
    \label{figradsphere}
\end{figure}

Given $x\in \R^n$, let $\pi_x: \R^n \setminus \{x\} \to \mathbb{S}^{n-1}$ be given by $\pi_x(y) = \frac{y-x}{|y-x|}$. This is the \textit{radial projection} of $y$ onto $x$. We denote radial projection onto the origin by $\pi_o$. We will be applying a radial projection on the sphere. To this end, given $\theta_0 \in \mathbb{S}^{n-1}$, let $$p_{\theta_0} := \pi_o \circ \pi_{\theta_0^\perp} : \mathbb{S}^{n-1} \setminus \{\pm \theta_0\} \to \mathbb{S}^{n-1} \cap \theta_0^\perp \simeq \mathbb{S}^{n-2},$$ see Figure \ref{figradsphere}. 

\bigskip
\begin{sloppypar}
\noindent {\bf Acknowledgments.} The author would like to thank Larry Guth, Kevin Ren, and Hong Wang. Additionally, the author would like to thank Richie Stokes for providing nicely hand-drawn figures for this article. The author was supported by the NSF GRFP.

It is a pleasure to dedicate this paper to Alex Iosevich in honor of his 60th birthday. His book \textit{A View from the Top} has been deeply influential for my career in harmonic analysis, and this discrete model was particularly inspired by Chapters 2 and 3 in said book. Alex has been a constant source of inspiration, and the author is grateful for his generosity and encouragement over many years.
\end{sloppypar}

\section{Proof of Theorem \ref{mainthm}} \label{sec2}

Let us hop right into the proof of Theorem \ref{mainthm}. Note that it suffices to prove Theorem \ref{mainthm} for all $\Lambda$ satisfying $|\Lambda| \geq \Lambda_0(m)$ for some absolute constant $\Lambda_0(m);$ indeed, if $|\Lambda|$ is smaller than this threshold, simply apply the Loomis--Whitney inequality instead and absorb the constant. 

As noted earlier, when $m = 0$ this follows by the Szemer\'edi--Trotter theorem, and we present the argument here for completeness. For $\theta\in \Lambda$, let 
\[
\mathcal L_\theta = \pi_{\theta^\perp}^{-1} (\pi_{\theta^\perp}(X)) \quad \quad \text{ and } \quad \quad \mathcal L = \bigsqcup_{\theta \in \Lambda} \mathcal L_\theta
\]
We now consider the set of incidences between $X$ and $\mathcal L$: 
\[
\mathcal I(X,\mathcal L) := \{(x,\ell) \in X \times \mathcal L : x\in \ell\}.
\]
Notice that for $\mathcal L_\theta \cap \mathcal L_{\theta'} = \emptyset$ for all nonantipodal $\theta,\theta'$. (Observe that we may assume $\Lambda$ has no two antipodal points by, at worst, worsening the implicit constant in the theorem by a factor of two.) Thus, we have 
\[
|\mathcal I(X,\mathcal L)| \sim \sum_{\theta \in \Lambda} | \mathcal I(X,\mathcal L_\theta)| = |X||\Lambda|.
\]
Now, let 
\[
s = \max_{\theta \in\Lambda} |\pi_{\theta^\perp}(X)|.
\]
By definition, we have $|\mathcal L_\theta|< s$ and $|\mathcal L| < s|\Lambda|.$
Using the Szemer\'edi--Trotter theorem with $|\mathcal L|< s|\Lambda|,$ we obtain 
\begin{align*}
|X||\Lambda| = \mathcal I(X,\mathcal L) &\leq c_{\mathrm{ST}} (|X|^{2/3} |\mathcal L|^{2/3} | |X| + |\mathcal L|) \\
&\leq c_{\mathrm{ST}} (|X|^{2/3} (s|\Lambda|)^{2/3} +  |X| + s |\Lambda|)
\end{align*}
Given $|\Lambda|>\Lambda_0(0) :=3 c_{\mathrm{ST}}$, the second term above cannot dominate; the remaining bounds give the result as claimed. Hence, throughout the rest of this section, we let $m\geq 1$ and suppose that the theorem holds for all smaller $m'$.

We will apply Beck's Theorem to a noncocircular set of points on the sphere. 

\begin{lemma} \label{spherebeck}
 If $\Lambda$ is not contained in $V\cap \mathbb{S}^{n-1}$ for all 2-dimensional linear subspaces $V$,
 there exists a $\theta_0 \in \Lambda$ such that 
 \[
 |p_{\theta_0}(\Lambda \setminus \{\pm \theta_0\})| \geq c_{\mathrm{B}} |\Lambda|.
 \]
\end{lemma}

The proof of Lemma \ref{spherebeck} follows immediately from Beck's theorem and a projective transformation. Fixing such a $\theta_0$, we will apply the inductive step to $(p_{\theta_0}(\Lambda \setminus \{\pm \theta_0\}), Y)$ where $Y = \pi_{\theta_0^\perp}(X)$. To this end, notice that if $\Lambda$ is not contained in a $(m+1)$-dimensional subspace of $\R^n$, $\pi_{\theta_0}(\Lambda \setminus \{\theta_0\}))$ is not contained in an $m$-dimensional subspace of $\theta_0^\perp$ for all $\theta_0 \in \mathbb{S}^{n-1}$. Given $\overline{\theta} \in p_{\theta_0}(\Lambda \setminus \{\pm\theta_0\})$, let $\theta \in \Lambda \setminus \{\pm \theta_0\}$ be such that $\overline{\theta} = p_{\theta_0}(\theta)$; we will pick a good choice of $\overline{\theta}$ momentarily.

We first pigeonhole $Y$ to have generically rich $\pi_{\theta_0}^{-1}$ fibers. To this end, let 
\[
Y_\omega = \{y \in Y : |X \cap \pi_{\theta_0^\perp}^{-1}(y)| \in [\omega ,2\omega)\}.
\]

\begin{lemma} \label{dyadpigeon}
    There exists a dyadic integer $\omega$ such that 
    \[
    \omega|Y_\omega| \geq \frac{|X|}{2\log |X|}.
    \]
\end{lemma}

\begin{proof}
    Using that such $Y_\omega$s partition $Y$, by pigeonholing there exists a dyadic $\omega$ such that 
    \[
    \frac{|X|}{\log |X|} \leq \sum_{y \in Y_\omega} |X\cap \pi_{\theta_0^\perp}^{-1}(y)| \leq 2\omega |Y_\omega|. \qedhere
    \] 
\end{proof}

Having rich fibers will allow us to compare $\pi_{\overline{\theta}^\perp}(Y) \subset \R^{n-2}$ with $\pi_{\theta^\perp}(X) \subset \R^{n-1}$. In particular, we have the following lemma.

\begin{lemma} \label{lem:fromtargettosource}
    Fix $\theta \in \Lambda$ with $\theta \not\in \{\pm \theta_0\}$. Given $Z\subseteq Y$ and $\omega \geq 1$ such that $|X\cap \pi_{\theta_0^{\perp}}^{-1}(y)|\geq \omega$ for all $y\in Z$, $$|\pi_{\theta^\perp}(X)|\geq \omega |\pi_{\overline{\theta}^\perp}(Z)|.$$
\end{lemma}

\begin{figure}[ht]
    \centering
    \includegraphics[width=.83\linewidth]{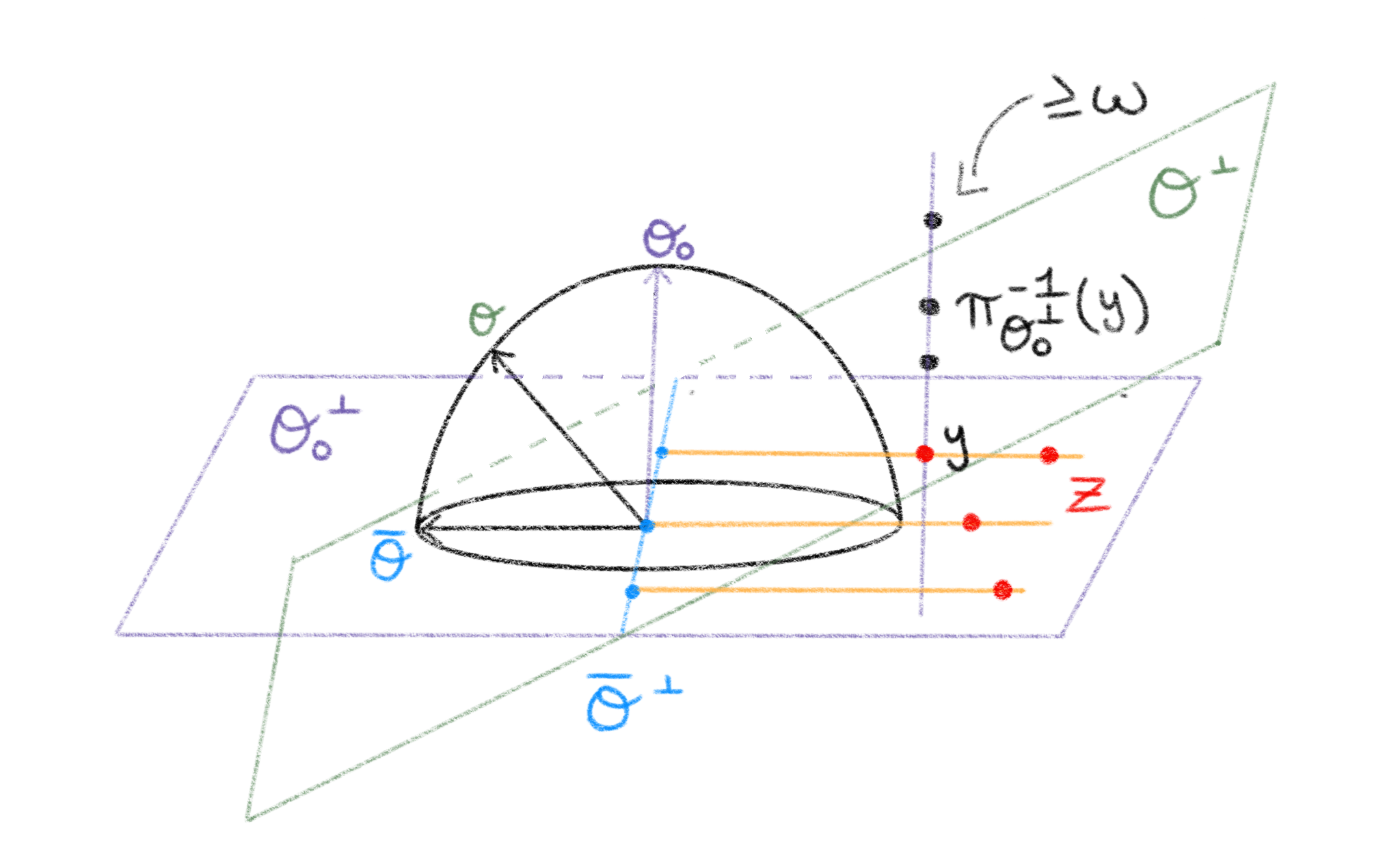}
    \caption{A pictorial proof of Lemma \ref{lem:fromtargettosource}.}
    \label{fig:lem}
\end{figure}

\newpage 

\begin{proof}
    The proof will follow more or less from Figure \ref{fig:lem}.

    Notice that (letting $\psi: \pi_{\overline{\theta}^\perp}|_{\theta^\perp}$), 
    \begin{equation} \label{lemeqn}
    |\pi_{\theta^\perp}(X)| \geq \sum_{p \in \pi_{\overline{\theta}^\perp}(Z)} |\psi^{-1}(p) \cap \pi_{\theta^\perp}(X)|.
    \end{equation}
    In the diagram, $p$ is one of the blue points in $\overline{\theta}^\perp$, and $\psi^{-1}(p) \cap \pi_{\theta^\perp}(Z)$ is precisely the points in the projection of $X$ in the orange fiber ``above'' it. Let $y\in \psi^{-1}(p) \cap Z$, so by definition $|X \cap \pi_{\theta_0^\perp}^{-1}(y)| \geq \omega$. Letting $\ell:= \pi_{\theta_0^\perp}^{-1}(y)$, it becomes clear that $\pi_{\theta^\perp}: \ell \to \theta^\perp$ is injective. Thus, 
    \[
    |\psi^{-1}(p) \cap \pi_{\theta^\perp}(X)| \geq |\pi_{\theta^\perp}(\pi_{\theta_0^\perp}^{-1}(y) \cap X)| \\
    \geq |\pi_{\theta_0^\perp}^{-1}(y)\cap X|\geq \omega.
\]
Plugging this into \eqref{lemeqn} concludes the proof.
\end{proof}

So, at this point, we simply need find a $\overline{\theta} \in \overline{\Lambda}:= p_{\theta_0}(\Lambda \setminus \{\pm \theta_0\})$ such that $|\pi_{\overline{\theta}^\perp}(Y_\omega)|$ is sufficiently large. Note that $\overline{\Lambda}$ is already nearly as large as it can be by Lemma \ref{spherebeck}. To this end, note that if $|\Lambda|> \Lambda_0(m) \geq c_\mathrm{B}^{-1} \max\{\Lambda_0(m-1),1\}$, it follows that 
\[
|p_{\theta_0}(\Lambda \setminus \{\pm \theta_0\})| \geq \Lambda_0(m-1).
\]
So, letting $\mu = |Y_\omega|$, we see 
\begin{align*}
    \max_{\overline{\theta} \in \overline{\Lambda}} |\pi_{\overline{\theta}^\perp}(Y_w)| &\geq \frac{c_{m-1}}{(\log \mu)^{m-1}} \min\{|\overline{\Lambda}|^{\frac{1}{m+1}} \mu^{\frac{m}{m+1}}, \mu\} \\
    &\gtrsim \frac{c_m}{(\log |X|)^{m-1}} \min\{|{\Lambda}|^{\frac{1}{m+1}} \mu^{\frac{m}{m+1}}, \mu\}.
\end{align*}
Plugging this into Lemma \ref{lem:fromtargettosource} we see 
\[
s \geq |\pi_{\theta^\perp}(X)| \geq \frac{c_m}{(\log |X|)^{m-1}} \min\{|{\Lambda}|^{\frac{1}{m+1}} \omega \mu^{\frac{m}{m+1}}, \omega \mu\}.
\]
Notice that the above is minimized as a function of $\mu$ (which we have no control over) when both terms are equal. As such, we do case work on whether or not $\mu \leq |\Lambda|$. If so, the second term is achieved, and we already have $\omega \mu \geq \frac{|X|}{\log |X|}$. 

Otherwise, the first term is achieved. In this case, by Lemma \ref{dyadpigeon}, we have 
\[
s \geq \frac{c_m}{(\log |X|)^{m-1}} |\Lambda|^{\frac{1}{m+1}} \cdot \frac{|X|}{2 \mu \log |X|} \mu^{\frac{m}{m+1}} \gtrsim \frac{|X|}{(\log |X|)^m} |\Lambda|^{\frac{1}{m+1}} \mu^{-\frac{1}{m+1}}.
\]
Notice that trivially, 
\[
\mu := |Y_\omega| \leq |Y| := |\pi_{\theta_0^\perp}(X)| \leq s.
\]
So, in total, we have 
\[
s \gtrsim \max\{\mu, \frac{|X|}{(\log |X|)^m} |\Lambda|^{\frac{1}{m+1}}\mu^{-\frac{1}{m+1}}\}.
\]
The maximum is achieved when the two agree, i.e. $\mu\approx_m |\Lambda|^{\frac{1}{m+1}} |X|^{\frac{m+1}{m+2}}$, and plugging this in concludes the proof.

\section{Proof of Corollary \ref{maincor}} \label{sec3}

The induction in $j$ is of a different nature from the induction in $m$ carried out in Section \ref{sec2}. There we compared $\pi_{\theta^\perp}(X)$ with $\pi_{\overline{\theta}^\perp}(Y)$, which cost us both the weight $\omega$ of Lemma \ref{lem:fromtargettosource} and the pigeonholing of Lemma \ref{dyadpigeon}. Here, by contrast, the direction $\theta_0$ along which we pass from $X$ to $Y$ is itself one of the directions being quotiented out, and the comparison becomes an identity; see Lemma \ref{lem:descent}. The only loss at each step is the one incurred in locating a single $\theta_0$ for which $\pi_{\theta_0^\perp}(X)$ is large, and that loss is supplied by Theorem \ref{mainthm}.

Writing $\Lambda\cap V$ for $\Lambda\cap V\cap \mathbb{S}^{n-1}$, the hypothesis of Corollary \ref{maincor} reads
\begin{equation}\label{eq:star}
  |\Lambda\cap V|\leq \epsilon|\Lambda| \qquad \text{for every subspace } V\subseteq \R^n \text{ with } \dim V\leq m+1 .
\end{equation}
Let $c_{\mathrm{B}} \in (0,1)$ denote the constant of Lemma \ref{lem:beck} below, and assume throughout that $\epsilon\leq \epsilon_0(m) := c_{\mathrm{B}}^{\,m+1}$.

Our first lemma is the quantitative form of Lemma \ref{spherebeck}: Beck's theorem produces not merely one direction $\theta_0$ whose radial projection does not collapse $\Lambda$, but a positive proportion of them. This is what lets us ask for a $\theta_0$ that is good for $\Lambda$ and good for $X$ at the same time.

\begin{lemma}\label{lem:beck}
There is an absolute constant $c_{\mathrm{B}}\in(0,1)$ with the following property. Let $\Lambda\subset \mathbb{S}^{n-1}$ be finite with no antipodal pair, and suppose that $|\Lambda\cap V|\leq c_{\mathrm{B}}|\Lambda|$ for every $2$-dimensional subspace $V$. Then
\[
  \Lambda^\sharp := \bigl\{\theta_0\in\Lambda : |p_{\theta_0}(\Lambda\setminus\{\theta_0\})| \geq c_{\mathrm{B}}|\Lambda|\bigr\}
  \qquad \text{satisfies} \qquad |\Lambda^\sharp| \geq c_{\mathrm{B}}|\Lambda|.
\]
\end{lemma}

\begin{proof}
Let $\mathcal V$ be the collection of $2$-dimensional subspaces $V$ with $|\Lambda\cap V|\geq 2$. If $\theta,\theta'\in\Lambda\setminus\{\pm\theta_0\}$ have $p_{\theta_0}(\theta)=p_{\theta_0}(\theta')$, then $\pi_{\theta_0^\perp}(\theta)$ and $\pi_{\theta_0^\perp}(\theta')$ are positive multiples of one another, so that $\theta,\theta'\in\langle\theta_0,\theta\rangle$; consequently
\[
  |p_{\theta_0}(\Lambda\setminus\{\theta_0\})| \geq \#\{V\in\mathcal V : \theta_0\in V\}.
\]
Summing over $\theta_0\in\Lambda$ and counting incidences in the other order,
\[
  \sum_{\theta_0\in\Lambda} |p_{\theta_0}(\Lambda\setminus\{\theta_0\})| \geq \sum_{V\in\mathcal V} |\Lambda\cap V| \geq 2|\mathcal V|.
\]
Applying a generic linear projection to $\R^3$, which is injective on $\Lambda$ and creates no new coincidences among the finitely many subspaces spanned by triples of points of $\Lambda$, we may apply Beck's theorem \cite{beck1983lattice} in the projective plane: there is an absolute $c_{\mathrm{B}}>0$ such that if no $2$-dimensional subspace contains more than $c_{\mathrm{B}}|\Lambda|$ points of $\Lambda$, then $|\mathcal V|\geq c_{\mathrm{B}}|\Lambda|^2$. Each of the $|\Lambda|$ summands above is at most $|\Lambda|$, and those with $\theta_0\notin\Lambda^\sharp$ are at most $c_{\mathrm{B}}|\Lambda|$, whence
\[
  2c_{\mathrm{B}}|\Lambda|^2 \leq |\Lambda^\sharp|\,|\Lambda| + (|\Lambda|-|\Lambda^\sharp|)\,c_{\mathrm{B}}|\Lambda| \leq |\Lambda^\sharp|\,|\Lambda| + c_{\mathrm{B}}|\Lambda|^2 ,
\]
so $|\Lambda^\sharp|\geq c_{\mathrm{B}}|\Lambda|$ as claimed.
\end{proof}

The next lemma is the identity promised above: quotienting by $\theta_0$ first costs nothing, because $\theta_0$ is one of the directions we are quotienting by in any case.

\begin{lemma}\label{lem:descent}
Let $\theta_0 \in \mathbb{S}^{n-1}$, put $Y=\pi_{\theta_0^\perp}(X)$, and let $\theta_1,\dots,\theta_j\in \mathbb{S}^{n-1}\setminus\{\pm\theta_0\}$ with $\overline{\theta}_i = p_{\theta_0}(\theta_i)$. Write $W = \langle\overline{\theta}_1,\dots,\overline{\theta}_j\rangle^\perp \cap \theta_0^\perp$ for the orthocomplement of $\langle\overline{\theta}_1,\dots,\overline{\theta}_j\rangle$ inside $\theta_0^\perp$. Then
\[
  P_{\langle\theta_0,\theta_1,\dots,\theta_j\rangle^\perp}(X) = P_W(Y).
\]
\end{lemma}

\begin{proof}
Since $\theta_i\neq\pm\theta_0$ we have $\pi_{\theta_0^\perp}(\theta_i)\neq 0$ and
\[
  \theta_i = \langle\theta_i,\theta_0\rangle\theta_0 + |\pi_{\theta_0^\perp}(\theta_i)|\,\overline{\theta}_i ,
\]
so that $\langle\theta_0,\theta_1,\dots,\theta_j\rangle = \langle\theta_0,\overline{\theta}_1,\dots,\overline{\theta}_j\rangle$. As each $\overline{\theta}_i\perp\theta_0$,
\[
  \langle\theta_0,\theta_1,\dots,\theta_j\rangle^\perp = \langle\overline{\theta}_1,\dots,\overline{\theta}_j\rangle^\perp\cap\theta_0^\perp = W.
\]
Because $W\subseteq\theta_0^\perp$, orthogonal projections onto nested subspaces compose, so $P_W = P_W\circ P_{\theta_0^\perp} = P_W\circ\pi_{\theta_0^\perp}$ and therefore $P_W(X)=P_W(Y)$.
\end{proof}

Finally we check that the hypothesis of Corollary \ref{maincor} is inherited by the radial projection, with $m$ dropping by one and $\epsilon$ worsening by a factor $c_{\mathrm{B}}^{-1}$.

\begin{lemma}\label{lem:inherit}
Suppose $\Lambda$ satisfies \eqref{eq:star}, let $\theta_0\in\Lambda$ and put $\overline{\Lambda} = p_{\theta_0}(\Lambda\setminus\{\theta_0\})$, and suppose $|\overline{\Lambda}|\geq c_{\mathrm{B}}|\Lambda|$. Then for every subspace $W\subseteq\theta_0^\perp$ with $\dim W\leq m$,
\[
  |\overline{\Lambda}\cap W| \leq \frac{\epsilon}{c_{\mathrm{B}}}|\overline{\Lambda}|.
\]
\end{lemma}

\begin{proof}
Put $V = \langle\theta_0\rangle\oplus W$, so that $\dim V\leq m+1$. If $\overline{\theta}\in\overline{\Lambda}\cap W$ and $\theta\in\Lambda\setminus\{\pm\theta_0\}$ satisfies $p_{\theta_0}(\theta)=\overline{\theta}$, then $\theta\in\langle\theta_0,\overline{\theta}\rangle\subseteq V$. Distinct $\overline{\theta}$ have disjoint preimages under $p_{\theta_0}$, so $|\overline{\Lambda}\cap W| \leq |\Lambda\cap V| \leq \epsilon|\Lambda| \leq (\epsilon/c_{\mathrm{B}})|\overline{\Lambda}|$ by \eqref{eq:star}.
\end{proof}

\begin{proof}[Proof of Corollary \textup{\ref{maincor}}]
We induct on $j$, the statement being claimed simultaneously for every ambient dimension $n\geq m+2$.

When $j=0$, \eqref{eq:star} gives $|\Lambda\cap V|\leq\epsilon|\Lambda|<|\Lambda|$, so $\Lambda$ is not contained in an $(m+1)$-dimensional subspace and Theorem \ref{mainthm} applies verbatim. As $E(0,m)=m$, this is exactly \eqref{impST}.

Let now $1\leq j\leq m$ and assume the corollary at level $(j-1,m-1)$. Write $L=\log|X|$ and
\[
  \Phi = \min\bigl\{|\Lambda|^{\frac{1}{m+2}}|X|^{\frac{m+1}{m+2}},|X|\bigr\},
  \qquad
  \Psi = \min\bigl\{|\Lambda|^{\frac{j+1}{m+2}}|X|^{\frac{m+1-j}{m+2}},|X|\bigr\}.
\]

Since $j\geq 1$ we have $m\geq 1$, so \eqref{eq:star} applies to $2$-dimensional subspaces and gives $|\Lambda\cap V|\leq\epsilon|\Lambda|\leq c_{\mathrm{B}}|\Lambda|$ for every such $V$. Lemma \ref{lem:beck} therefore provides $\Lambda^\sharp$ with $|\Lambda^\sharp|\geq c_{\mathrm{B}}|\Lambda|$. For any $V$ with $\dim V\leq m+1$ we have $|\Lambda^\sharp\cap V|\leq|\Lambda\cap V|\leq\epsilon|\Lambda|<|\Lambda^\sharp|$, so $\Lambda^\sharp$ is not contained in an $(m+1)$-dimensional subspace and Theorem \ref{mainthm} applies to the pair $(X,\Lambda^\sharp)$. Choosing $\theta_0\in\Lambda^\sharp$ realising the maximum and putting $Y=\pi_{\theta_0^\perp}(X)$, we obtain
\begin{equation}\label{eq:Ylower}
  |Y| \geq \frac{c_m}{L^m}\min\bigl\{|\Lambda^\sharp|^{\frac{1}{m+2}}|X|^{\frac{m+1}{m+2}},|X|\bigr\}
  \geq \frac{c_m c_{\mathrm{B}}}{L^m}\,\Phi =: t,
\end{equation}
where we used $c_{\mathrm{B}}^{1/(m+2)}\geq c_{\mathrm{B}}$.

Since $\theta_0\in\Lambda^\sharp$ we have $|\overline{\Lambda}|\geq c_{\mathrm{B}}|\Lambda|$ for $\overline{\Lambda}=p_{\theta_0}(\Lambda\setminus\{\theta_0\})$, so Lemma \ref{lem:inherit} shows that $\overline{\Lambda}\subset\mathbb{S}^{n-2}\subset\theta_0^\perp$ satisfies \eqref{eq:star} at level $m-1$ with constant $\epsilon/c_{\mathrm{B}}\leq c_{\mathrm{B}}^{\,m}=\epsilon_0(m-1)$. Applying the inductive hypothesis to the pair $(Y,\overline{\Lambda})$ inside $\theta_0^\perp\simeq\R^{n-1}$, with parameters $(j-1,m-1)$, produces $\overline{\theta}_1,\dots,\overline{\theta}_j\in\overline{\Lambda}$ with
\[
  \bigl|P_{\langle\overline{\theta}_1,\dots,\overline{\theta}_j\rangle^\perp}(Y)\bigr|
  \geq \frac{\gamma'}{(\log|Y|)^{E(j-1,m-1)}}\min\bigl\{|\overline{\Lambda}|^{\beta}|Y|^{\alpha},|Y|\bigr\},
\]
where $\alpha = \frac{m-j+1}{m+1}$ and $\beta = \frac{j}{m+1}$. Using $\log|Y|\leq L$ together with $|\overline{\Lambda}|\geq c_{\mathrm{B}}|\Lambda|$ and $\alpha+\beta=1$,
\begin{equation}\label{eq:afterIH}
  \bigl|P_{\langle\overline{\theta}_1,\dots,\overline{\theta}_j\rangle^\perp}(Y)\bigr|
  \geq \frac{\gamma' c_{\mathrm{B}}}{L^{E(j-1,m-1)}}\min\bigl\{|\Lambda|^{\beta}|Y|^{\alpha},|Y|\bigr\}.
\end{equation}

The function $u\mapsto\min\{|\Lambda|^\beta u^\alpha, u\}$ is nondecreasing, so by \eqref{eq:Ylower} we may replace $|Y|$ by $t$ in \eqref{eq:afterIH}. Suppose first that $|\Lambda|\leq|X|$, so that $\Phi = |\Lambda|^{\frac{1}{m+2}}|X|^{\frac{m+1}{m+2}}$ and $\Psi = |\Lambda|^{\frac{j+1}{m+2}}|X|^{\frac{m+1-j}{m+2}}$. A direct computation of exponents gives
\[
  |\Lambda|^\beta\Phi^\alpha
  = |\Lambda|^{\frac{j}{m+1}+\frac{m-j+1}{(m+1)(m+2)}}|X|^{\frac{m-j+1}{m+2}}
  = |\Lambda|^{\frac{(j+1)(m+1)}{(m+1)(m+2)}}|X|^{\frac{m+1-j}{m+2}} = \Psi,
\]
while $\Phi/\Psi = (|X|/|\Lambda|)^{j/(m+2)}\geq 1$. Since $L\geq 1$, $\alpha\leq 1$ and $c_m c_{\mathrm{B}}\leq 1$, it follows that
\[
  \min\bigl\{|\Lambda|^\beta t^\alpha, t\bigr\}
  = \min\bigl\{(c_m c_{\mathrm{B}})^\alpha \Psi L^{-m\alpha},\, c_m c_{\mathrm{B}}\Phi L^{-m}\bigr\}
  \geq c_m c_{\mathrm{B}}\,\Psi\,L^{-m}.
\]
If instead $|\Lambda|>|X|$ then $\Phi=\Psi=|X|$ and $|\Lambda|>|X|\geq t$, whence $|\Lambda|^\beta t^\alpha \geq t^\beta t^\alpha = t$ and again $\min\{|\Lambda|^\beta t^\alpha,t\} = t = c_m c_{\mathrm{B}}\Psi L^{-m}$. In either case \eqref{eq:afterIH} becomes
\[
  \bigl|P_{\langle\overline{\theta}_1,\dots,\overline{\theta}_j\rangle^\perp}(Y)\bigr|
  \geq \frac{\gamma' c_{\mathrm{B}}^2 c_m}{L^{E(j-1,m-1)+m}}\,\Psi .
\]

It remains to identify the exponent and to return to $X$. Since $\binom{j+1}{2} = \binom{j}{2}+j$,
\begin{align*}
  E(j-1,m-1)+m &= j(m-1)-\binom{j}{2}+m = (j+1)m - j - \binom{j}{2} \\
  &= (j+1)m - \binom{j+1}{2} = E(j,m).
\end{align*}
Finally, choose $\theta_i\in\Lambda\setminus\{\pm\theta_0\}$ with $p_{\theta_0}(\theta_i)=\overline{\theta}_i$ for $1\leq i\leq j$. By Lemma \ref{lem:descent},
\[
  \bigl|P_{\langle\theta_0,\theta_1,\dots,\theta_j\rangle^\perp}(X)\bigr|
  = \bigl|P_{\langle\overline{\theta}_1,\dots,\overline{\theta}_j\rangle^\perp}(Y)\bigr|,
\]
which completes the induction with $\gamma_\epsilon = \gamma' c_{\mathrm{B}}^2 c_m$.
\end{proof}

\printbibliography

\end{document}